\documentclass[a4paper,12pt]{amsart}

\usepackage{amsmath,amssymb,amsthm}
\usepackage{indentfirst}
\usepackage{dutchcal}
\usepackage[numbers,compress,sort]{natbib}
\usepackage[colorlinks=true,
	linkcolor=blue,
	citecolor=blue,
	urlcolor=blue,
	filecolor=blue,
	menucolor=blue,
	runcolor=blue]{hyperref}

\newtheorem{theorem}{Theorem}[section]
\newtheorem{lemma}[theorem]{Lemma}
\newtheorem{proposition}[theorem]{Proposition}
\theoremstyle{remark}
\newtheorem{remark}[theorem]{Remark}
\newtheorem*{remark*}{Remark}

\numberwithin{equation}{section}

\newcommand{\Oct}{\mathbb O}
\newcommand{\Hq}{\mathbb H}
\newcommand{\R}{\mathbb R}
\newcommand{\Ztwo}{\mathbb Z_{2}}
\newcommand{\Cio}{\mathbb C_{e_4}}

\DeclareMathOperator{\Span}{span}
\DeclareMathOperator{\id}{id}

\title[A complete solution to two questions of I. M. James]{A complete solution to two questions of James}

\author[C. Qian]{Chao Qian}
\address{School of Mathematics and Statistics, Beijing Institute of Technology, Beijing 100081, P. R. China}
\email{6120150035@bit.edu.cn}

\author[H. Y. Sun]{Haoyang Sun}
\address{School of Mathematics and Systems Science, Wuhan University of Science and Technology, Wuhan 430065, P. R. China}
\email{hysun@wust.edu.cn}

\author[H. X. Tan]{Huixin Tan}
\address{School of Mathematical Sciences, Laboratory of Mathematics and Complex Systems, Beijing Normal University, Beijing 100875, P. R. China}
\email{hxtan@mail.bnu.edu.cn}

\author[Z. Z. Tang]{Zizhou Tang}
\address{Chern Institute of Mathematics \& LPMC, Nankai University, Tianjin 300071, P. R. China}
\email{zztang@nankai.edu.cn}

\author[W. J. Yan]{Wenjiao Yan}
\address{School of Mathematical Sciences, Laboratory of Mathematics and Complex Systems, Beijing Normal University, Beijing 100875, P. R. China}
\email{wjyan@bnu.edu.cn}

\thanks{The project is partially supported by the NSFC (No. 12271038, 12371048, 12526205) and Nankai Zhide Foundation}

\begin{document}

\raggedbottom

\begin{abstract}
In 1958, I. M. James introduced octonionic Stiefel spaces
$V_k(\mathbb O^n)$ and posed two fundamental questions about them.
These two long-standing questions are answered completely in the
present paper:
(1). For $1\leq l<k\leq n$, the natural projection
$V_k(\mathbb O^n)\to V_l(\mathbb O^n)$ is a Serre fibration
if and only if $k=2$ and $l=1$.
(2). For $1\leq k\leq n$, $V_k(\mathbb O^n)$ is a topological
manifold if and only if $k\leq3$.
Moreover, for $4\leq k\leq n$, $V_k(\mathbb O^n)$ is not even
a $\mathbb Z_2$-homology manifold.
\end{abstract}

\maketitle
\enlargethispage{2pt}

\section{Introduction}\label{sec:introduction}

For $\mathbb F=\R,\mathbb C,\Hq$, let $\mathbb G_n=O(n),U(n),Sp(n)$, respectively. The Stiefel manifold of orthonormal $k$-frames is the compact homogeneous space $V_k(\mathbb F^n)\cong \mathbb G_n/\mathbb G_{n-k}.$ For $1\leq l<k\leq n$, the projection
$$p^n_{k,l}:V_k(\mathbb F^n)\longrightarrow V_l(\mathbb F^n),
\qquad
(v_1,\ldots,v_k)\longmapsto(v_{k-l+1},\ldots,v_k),
$$
is a smooth homogeneous fiber bundle induced by the standard inclusions
$$\mathbb G_{n-k}\subset \mathbb G_{n-l}\subset \mathbb G_n.$$
Its typical fiber is
$\mathbb G_{n-l}/\mathbb G_{n-k}\cong V_{k-l}(\mathbb F^{n-l}).$
Thus, the bundle structure follows from the transitive action of the classical group $\mathbb G_n$ on the base. The existence of a global cross-section, however, is a separate problem: such a section amounts to a continuous choice of an orthonormal $(k-l)$-frame in the orthogonal complement of each $l$-frame. James developed the homotopy-theoretic study of this cross-section problem in his papers and monograph \cite{James1958,James1959,James1977}.

Now, it is natural to recall the octonionic analogues of Stiefel manifolds. For $u=(u_1,\ldots,u_n)$ and $v=(v_1,\ldots,v_n)$ in \(\Oct^n\), set $\langle u,v\rangle_{\mathbb O}
:=\sum_{\nu=1}^{n}u_\nu\overline{v_\nu}.$
James defined the \textit{octonionic Stiefel space} as
\begin{equation}\label{eq:stiefel-definition}
	V_k(\Oct^n)=\left\{(x_1,\ldots,x_k)\in(\Oct^n)^k:\langle x_i,x_j\rangle_{\Oct}=\delta_{ij}\text{ for }1\leq i,j\leq k\right\}
\end{equation}
with its subspace topology.
Equivalently, a frame \((x_1,\ldots,x_k)\) is also represented as a \(k\times n\) matrix whose \(i\)-th row is \(x_i\).
For \(1\leq l<k\leq n\), James considered the natural projection
\[
	\pi_{k,l}^{n}:V_k(\Oct^n)\longrightarrow V_l(\Oct^n),
	\qquad
	(x_1,\ldots,x_k)\longmapsto(x_{k-l+1},\ldots,x_k).
\]
Then he asked the following fundamental questions \cite{James1958}:

(1) Is the projection $\pi_{k,l}^{n}$ a fiber map?

(2) Is $V_{k}(\mathbb{O}^n)$ a manifold?

Although the octonionic Stiefel space can be easily defined by similar orthonormality conditions, the classical homogeneous-space construction does not extend directly to this setting. The nonassociativity of $\mathbb O$ and the absence, in general, of a transitive group action analogous to those in the associative cases prevent the usual homogeneous-space argument from providing a general fiber-bundle structure.

In this paper, James' first question is interpreted in the sense of Serre: namely, we ask whether the projection $\pi_{k,l}^n$ has the homotopy lifting property with respect to every disk, or equivalently, the relative homotopy lifting property with respect to every CW pair $(X,A)$, where $A$ is a subcomplex of $X$ \cite[p.~376]{Hatcher2002}. Recall that a Hurewicz fibration has the homotopy lifting property with respect to arbitrary topological spaces and is therefore a Serre fibration \cite[Definition~6, p.~550]{Ungar1969}. Every locally trivial topological fiber bundle is a Serre fibration \cite[Proposition~4.48]{Hatcher2002}. Moreover, for a compact Hausdorff base space, every locally trivial fiber bundle over it is numerable and hence a Hurewicz fibration by Dold's theorem \cite{Dold1963}. Thus, for the projections considered here, we have the implications
$$
\text{locally trivial fiber bundle}
\Longrightarrow
\text{Hurewicz fibration}
\Longrightarrow
\text{Serre fibration}.
$$
Throughout, we mainly work in James' original parameter range $1\leq l<k\leq n$. Unless explicitly stated otherwise, all manifolds are assumed to be finite-dimensional, Hausdorff, second-countable, and without boundary.

For $k=2$, several geometric features of classical Stiefel manifolds persist. James \cite{James1958} proved that $\pi_{2,1}^n$ is an $S^{8n-9}$-bundle over $S^{8n-1}$, and hence $V_2(\mathbb O^n)$ is parallelizable by \cite{Sutherland1964}. The existence of a global cross-section of this sphere bundle is more delicate: James showed that one exists for $n=240$, and Qian, Tang and Yan subsequently established the sharp criterion that $\pi_{2,1}^n$ admits a global cross-section if and only if $240$ divides $n$ \cite{QianTangYanClifford2022}. By contrast, the homogeneous-space description is far more restrictive: $V_2(\mathbb O^2)\cong \operatorname{Spin}(9)/G_2$, whereas Kramer \cite{Kramer2002} proved that $V_2(\mathbb O^n)$ is not a  homogeneous space for $n>2$.

The first substantial progress on James' questions was made by Qian, Tang and Yan \cite{QianTangYan2022}. By \cite[Theorem~1.1]{QianTangYan2022}, the natural projection $\pi_{k,l}^{n}$ is not a Serre fibration for $2\leq l<k\leq n$ with $k-l=1$. Sun subsequently proved that
$\pi_{k,l}^{n}$ is not a fiber bundle for $2\leq l<k\leq n$ with
$k-l\in\{2,3\}$ \cite{Sun2026}. To address James' second question, let $E_1,\ldots,E_{m-1}$ be a Clifford system of skew-symmetric endomorphisms of $\R^l$ satisfying $E_\alpha E_\beta+E_\beta E_\alpha=-2\delta_{\alpha\beta}I_l$ ($1\leq\alpha,\beta\leq m-1$). Qian, Tang and Yan introduced the space $\Omega_{l,m}$ of orthonormal triples $(a,b,c)$ in $\R^l$ with
\[
\langle a,E_\alpha b\rangle=\langle b,E_\alpha c\rangle=\langle c,E_\alpha a\rangle=0,
\qquad 1\leq\alpha\leq m-1.
\]
For the definite Clifford system with $m=8$, one has $V_3(\Oct^n)\cong\Omega_{8n,8}$ \cite[Remark~1.1(4)]{QianTangYan2022}. By \cite[Theorem~1.2]{QianTangYan2022}, every nonempty $\Omega_{l,m}$ is a regular submanifold of $\R^{3l}$ with a trivial normal bundle. In particular, $V_3(\Oct^n)$ is a closed smooth manifold of dimension $3(8n-9)$, and they further established that it is path-connected and parallelizable.
However, for $n\geq k\geq 4$, they found both regular and critical points of the Gram map $\mathcal F_k\colon M_{k\times n}(\Oct)\to\mathfrak h(k,\Oct)$, $X\mapsto XX^*-I_k$, in $V_k(\Oct^n)=\mathcal F_k^{-1}(0)$ \cite[Propositions~4.2--4.3]{QianTangYan2022}. Remarkably, Qian, Tang and Yan observed that, unlike classical Stiefel manifolds, $V_k(\Oct^n)$ can be nonempty even for $k>n$. For example, $V_4(\Oct^2)\neq\varnothing$ \cite[Remark~1.2]{QianTangYan2022}.



Despite this progress, both of James' questions remained unresolved in general. For the first question, previous work determined which adjacent projections are Serre fibrations and ruled out local triviality in certain nonadjacent cases, but left the Serre fibration property open in general. For the second question, the existence of critical points of the Gram map does not by itself determine whether the underlying real algebraic set is locally Euclidean. As the main result of this paper, the following theorem provides complete answers to both of James' questions.

\begin{theorem}\label{thm:main}
	The following statements hold.
	\begin{enumerate}
		\item If \(1\leq l<k\leq n\), then \(\pi_{k,l}^{n}:V_k(\Oct^n)\to V_l(\Oct^n)\) is a Serre fibration if and only if \((k,l)=(2,1)\).
		Moreover, this is  the only case in which it is a locally trivial smooth fiber bundle.
		\item If \(1\leq k\leq n\), then \(V_k(\Oct^n)\) is a topological manifold if and only if \(k\leq3\).
		More precisely, it is a smooth manifold for $k\leq3$, whereas for $4\leq k\leq n$ it is not even a $\Ztwo$-homology manifold.
	\end{enumerate}
\end{theorem}

Beyond settling James' topological questions, Theorem~\ref{thm:main}, together with the earlier results for $k=2,3$, singles out $V_2(\Oct^n)$ and $V_3(\Oct^n)$ as two distinctive families of smooth, parallelizable manifolds lying largely outside the classical homogeneous framework. Whereas James approached these spaces primarily from a homotopy-theoretic viewpoint, their smooth structure opens a new arena for differential and complex geometry. For example, it is natural to ask whether $V_3(\Oct^n)$ (and $V_2(\Oct^n)$ for $n>2$) admits a Riemannian metric of nonnegative sectional curvature. Likewise, since $V_2(\Oct^n)$ is even-dimensional and parallelizable---and hence almost complex---one may ask whether it admits an integrable complex structure, and similarly investigate complex structures on the even-dimensional, parallelizable product $V_3(\Oct^n)\times S^1$. More broadly, classical geometric and analytic questions studied for real, complex, and quaternionic Stiefel manifolds now admit natural octonionic counterparts on $V_2(\Oct^n)$ and $V_3(\Oct^n)$.

At the end of this section, we outline the proofs of the two parts of Theorem \ref{thm:main}.
For part~(1), we distinguish the cases $l\geq 2$ and $l=1$.
When $l\geq 2$, we construct a path in the base together with a point in the fiber over its initial point admitting no lift. Hence $\pi_{k,l}^n$ fails the path-lifting property and is not a Serre fibration.
For $l=1$ and $k\geq 3$, if $\pi_{k,1}^n$ were a Serre fibration, then at every regular point of the total space $V_k(\mathbb{O}^n)$ the containing fiber would have the local $\mathbb{Z}_2$-homology of a Euclidean space (Lemma~\ref{lem:serre-local-homology}).
When $k=3$, however, we exhibit such a regular point at which the fiber germ is homeomorphic to $\bigl(\mathbb{R}^8\times C(V_2(\mathbb{R}^{8(n-2)})),(0,o)\bigr)$, where $o$ denotes the cone vertex, and hence has nonzero local $\mathbb{Z}_2$-homology in three degrees.
We then extend this obstruction to all $n\geq k>3$ via finite $2$-group actions.
In the remaining case $(k,l)=(2,1)$, the projection $\pi_{2,1}^n$ is James' smooth sphere bundle \cite{James1958}.

For part~(2), we first consider the fixed-point set $Z$ of a $(\mathbb{Z}_2)^3$-action on $V_4(\mathbb{O}^4)$ and show that at a distinguished point $X_0\in Z$, the germ $(Z,X_0)$ is homeomorphic to $\bigl(\mathbb{R}^5\times\{(x,y)\in\mathbb{R}^2 : xy=0\},\,(0,(0,0))\bigr)$.
Then $H_6(Z,Z\setminus\{X_0\};\mathbb{Z}_2)\cong(\mathbb{Z}_2)^3,$ and $Z$ is not a $\mathbb{Z}_2$-homology manifold. By local Smith theory, neither is $V_4(\mathbb{O}^4)$.
For general $n\geq k\geq 4$, a suitable finite $2$-group action on $V_k(\mathbb{O}^n)$ has fixed-point set $V_4(\mathbb{O}^4)\times(S^7)^{k-4}$.
Since this product fails to be a $\mathbb{Z}_2$-homology manifold by the case $n=k=4$, a further application of local Smith theory shows that $V_k(\mathbb{O}^n)$ is not a $\mathbb{Z}_2$-homology manifold.

The remainder of the paper is organized as follows. Section~\ref{sec:framework} develops the algebraic and local-topological preliminaries. Sections~\ref{sec:projections} and~\ref{sec:manifolds} establish parts~(1) and~(2) of Theorem~\ref{thm:main}, respectively.

\section{Preliminaries}\label{sec:framework}

In Section~\ref{sec:framework}, we prepare the necessary topological lemmas that will be used in Sections~\ref{sec:projections} and \ref{sec:manifolds}. First, we establish the two-component Morse--Bott model governing the singular fiber in Section~\ref{sec:projections}.

\begin{lemma}\label{lem:conic}
	Let \(G=(G_1,\ldots,G_m):(\R^N,0)\to(\R^m,0)\) be smooth with \(m\geq2\), and put \(\mathcal G=G^{-1}(0)\).
	Assume that, after relabelling the components, the differentials of \(G_1,\ldots,G_{m-2}\) are linearly independent at \(0\).
	Let
    \[
    W=\{x\in\mathbb R^N : G_i(x)=0,\; 1\leq i \leq m-2\}
    \]
    near \(0\), and \(g=(g_1,g_2)\) be the restriction of \((G_{m-1},G_m)\) to \(W\).
    Let \(\mathcal S\subset W\) be a smooth embedded submanifold through \(0\) contained in \(\mathcal G\) such that \(dg_x=0\) on \(T_x W\) for all \(x\in\mathcal S\) near \(0\).
Assume that there exist local coordinates \((u,v)\in\R^{\dim\mathcal S}\times\R^{2h}\) on \(W\) centered at \(0\), with \(h\geq 2\) and \(\mathcal S=\{v=0\}\) near \(0\), and an invertible linear combination of \(g_1,g_2\) whose Hessian matrices \(P_1,P_2\) in the \(v\)-variables at \((0,0)\) satisfy
\[
	P_1^2=P_2^2=I_{2h},
	\qquad
	P_1P_2+P_2P_1=0.
\]
    Then there is a homeomorphism of pairs
	\[
		(U,\{0\})\cong\bigl(U',\{(0,o)\}\bigr),
	\]
	where \(U\subset \mathcal G\) is an open neighborhood of \(0\), \(U'\subset \mathbb{R}^{\dim\mathcal S}\times C(V_2(\mathbb{R}^h))\) is an open neighborhood of \((0,o)\), and \(o\) is the vertex of the cone.
\end{lemma}

\begin{proof}
	Since \(DG_1(0),\ldots,DG_{m-2}(0)\) are linearly independent, the implicit function theorem shows that \(W\) is a smooth submanifold of \(\R^N\) near \(0\).
    By the definition of \(g\), we have \(\mathcal G=g^{-1}(0)\) near \(0\).

	On \(\mathcal S\), we have \(g(u,0)=0\) and \(Dg(u,0)=0\).
	Differentiating \(Dg_i(u,0)=0\) in the \(u\)-directions gives \(D_u^2g_i(u,0)=0\) and \(D_uD_vg_i(u,0)=0\).
	Meanwhile, we have that \(D_v^2g_i(u,0)\) equals \(P_i\) at \(u=0\) and is invertible near \(u=0\).

	Applying the implicit function theorem to \(D_vg_i(u,v)=0\), we solve uniquely for \(v\) as a function of \(u\) near the origin.
	Since \(D_vg_i(u,0)=0\) for all nearby \(u\), we know that the solution is \(v=0\).
	Since the full differential also vanishes there,  \(\mathcal S\) is exactly the local critical set of \(g_i\).
	Along \(\mathcal S\), the kernel of the Hessian is \(T\mathcal S\).
	Thus \(\mathcal S\) is a Morse--Bott critical submanifold for both components.

	For \(\theta\in S^{2h-1}\) and real \(\rho\) near \(0\), we define
	\[
		\widehat g(u,\rho,\theta)
		=\int_0^1(1-t)D_v^2g(u,t\rho\theta)[\theta,\theta]\,dt.
	\]
	Furthermore, \(\widehat g(u,\rho,\theta)\) is a smooth map near \(\rho=0\).
    By Taylor's formula in the \(v\)-variables, we obtain
    \begin{equation}\label{equ:Taylor}
        g(u,\rho\theta)=\rho^2\widehat g(u,\rho,\theta)
    \end{equation}
	Define the quadratic map \(\mathcal Q\) on \(\mathbb R^{2h}\) by \(\mathcal Q(\theta)=\bigl(\langle P_1\theta,\theta\rangle,\langle P_2\theta,\theta\rangle\bigr)\).
    For \((u,\rho)=(0,0)\), the integral formula gives \(\widehat g(0,0,\theta)=\frac12\mathcal Q(\theta)\).
	At a zero \(\theta\in S^{2h-1}\) of \(\mathcal Q\), we have \(\langle P_i\theta,\theta\rangle=0\) for \(i=1,2\).
	Thus \(P_i\theta\) is tangent to the sphere at \(\theta\).
    By the anticommutation relation, we get
	\[
		\langle P_1\theta,P_2\theta\rangle
		=\frac12\langle\theta,(P_1P_2+P_2P_1)\theta\rangle=0.
	\]
	The spherical gradients of the components of \(\mathcal Q\) at such a point are \(2P_1\theta\) and \(2P_2\theta\), so the angular differential is surjective there.

	The orthogonal involution \(P_2\) exchanges the \(+1\) and \(-1\) eigenspaces of \(P_1\), so each has dimension \(h\).
	An orthonormal basis of the positive eigenspace and its image under \(P_2\) give coordinates \((x,y)\in\R^h\oplus\R^h\) in which
	\[
		\mathcal Q(x,y)=\bigl(\|x\|^2-\|y\|^2,2\langle x,y\rangle\bigr).
	\]
	On the unit sphere its zero set \(\mathcal Q^{-1}(0)\cap S^{2h-1}\) is thus identified with \(V_2(\R^h)\) by \((x,y)\mapsto(\sqrt2x,\sqrt2y)\).

	Next, we work on \(\Omega\times S^{2h-1}\), where \(\Omega\) is a small open ball centered at \((0,0)\) in \(\R^{\dim\mathcal S +1}\).
	The zeros of \(\widehat g(0,0,\cdot)\) form the set \(L=\mathcal Q^{-1}(0)\cap S^{2h-1}\).
	The preceding calculation gives \(L\cong V_2(\R^h)\) and shows that \(D_\theta\widehat g(0,0,\theta)\) is surjective for every \(\theta\in L\).

	After shrinking \(\Omega\), the angular differential is surjective at every zero of \(\widehat g\).
	Otherwise, take zeros \((u_j,\rho_j,\theta_j)\) with \((u_j,\rho_j)\to(0,0)\) at which \(D_\theta\widehat g\) has rank less than \(2\).
	By compactness of the sphere, we have a subsequence converging to \((0,0,\theta)\).
	The angular differential has rank \(2\) at this limit, hence also along the subsequence for large \(j\).
	
	Set \(\widehat{\mathcal G}=\widehat g^{-1}(0)\subset \Omega\times S^{2h-1}\).
	For any point of \(\widehat{\mathcal G}\), the differential \(D\widehat g\) is surjective in \(\theta\) directions.
	Thus \(0\) is a regular value.
    From the regular value theorem, we obtain that \(\widehat{\mathcal G}\) is a smooth submanifold.
	Let \(\operatorname{pr}:\widehat{\mathcal G}\to \Omega\) be the projection \((u,\rho,\theta)\mapsto(u,\rho)\).
	For \((u,\rho,\theta)\in\widehat{\mathcal G}\) and \(\xi\in T_{(u,\rho)}\Omega\), since the angular differential is surjective, we choose \(\eta\in T_\theta S^{2h-1}\) such that
	\[
		D_{(u,\rho)}\widehat g\,\xi+D_\theta\widehat g\,\eta=0.
	\]
	Then \((\xi,\eta)\in T_{(u,\rho,\theta)}\widehat{\mathcal G}\) and \(D\operatorname{pr}(\xi,\eta)=\xi\), proving that \(\operatorname{pr}\) is a submersion.
	For every compact subset \(A\subset \Omega\), the inverse image \(\operatorname{pr}^{-1}(A)\) is closed in \(A\times S^{2h-1}\) and hence compact.
	Thus \(\operatorname{pr}\) is proper, and its image is both open and closed in \(\Omega\).
	Since the central fiber \(\{(0,0)\}\times L\) is nonempty and \(\Omega\) is connected, the projection is surjective.
	By Ehresmann's fibration theorem \cite[Proposition~1, p.~1611]{Ehresmann1947}, as stated for proper submersions in \cite[Theorem~8.5.10]{Dundas2018}, there exists a fiber-preserving diffeomorphism
	\[
		\operatorname{pr}^{-1}(\Omega_0)\cong \Omega_0\times L
	\]
	over some open neighborhood \(\Omega_0\subset \Omega\) of \((0,0)\).

    Choose a closed ball \(D\) of positive radius centered at \(0\) in the \(u\)-space and \(\varepsilon>0\) such that \(D\times[-\varepsilon,\varepsilon]\subset \Omega_0\) and the image of the \((u,v)\)-chart on \(W\) contains \(D\times\{v\in\R^{2h}:\|v\|\leq\varepsilon\}\).
	In the trivialization over \(D\times[0,\varepsilon]\), let \(\theta(u,\rho,\lambda)\in S^{2h-1}\) denote the angular coordinate of the point of \(\widehat{\mathcal G}\) corresponding to \((u,\rho,\lambda)\), where \(\lambda\in L\).
	For each fixed \((u,\rho)\), the map \(\lambda\mapsto\theta(u,\rho,\lambda)\) is a diffeomorphism from \(L\) onto the zero set of \(\widehat g(u,\rho,\cdot)\) in \(S^{2h-1}\).
	In these coordinates the polar map is given by
	\[
		\Phi(u,\rho,\lambda)
		=\bigl(u,\rho\theta(u,\rho,\lambda)\bigr).
	\]
	Put \(\mathcal G_D=\mathcal G\cap(D\times\overline B_\varepsilon(0))\), where \(\overline B_\varepsilon(0)\) is the closed ball in the \(v\)-variables.
	From \eqref{equ:Taylor}, we know that \(\Phi\) takes values in \(\mathcal G_D\).
	For \((u,v)\in \mathcal G_D\) with \(v\neq0\), its preimage must have \(\rho=\|v\|\) and angular coordinate \(\theta=v/\|v\|\).
	The identity \eqref{equ:Taylor} implies that \(\widehat g(u,\|v\|,v/\|v\|)=0\), so the trivialization gives a unique \(\lambda\in L\) corresponding to this angular coordinate.
	For each \(u\in D\), the preimage of \((u,0)\) is exactly the nonempty set \(\{u\}\times\{0\}\times L\), since \(\Phi\) preserves \(u\) and satisfies \(\|v\|=\rho\).

	Let \(C_\varepsilon(L)=([0,\varepsilon]\times L)/(\{0\}\times L)\) denote the truncated cone with vertex \(o\).
	This cone is compact as a quotient of the compact space \([0,\varepsilon]\times L\).
	Since \(L\subset S^{2h-1}\), scalar multiplication induces a continuous injection \(C_\varepsilon(L)\to\R^{2h}\), given by \([\rho,\lambda]\mapsto\rho\lambda\), so the cone is Hausdorff.
	The natural projection \((u,\rho,\lambda)\mapsto(u,[\rho,\lambda])\) onto \(D\times C_\varepsilon(L)\) is continuous and surjective.
	Its domain is compact, so it sends closed sets to compact, hence closed, subsets of its Hausdorff target.
	It is therefore a quotient map.
	Its point inverses agree with those of \(\Phi\) by the preceding calculation, so \(\Phi\) descends to a continuous bijection
	\[
		\overline{\Phi}\colon D\times C_\varepsilon(L)\longrightarrow \mathcal G_D.
	\]
	This bijection is a homeomorphism because its domain is compact and \(\mathcal G_D\) is Hausdorff.

	By construction, \(\overline{\Phi}(u,o)=(u,0)\) for every \(u\in D\), and \(\|v\|=\rho\) whenever \(\overline{\Phi}(u,[\rho,\lambda])=(u,v)\).
	Restricting to \(u\in\operatorname{int}D\) and \(0\leq\rho<\varepsilon\) thus identifies the open neighborhood \(\operatorname{int}D\times
    \{[\rho,\lambda]\in C(L):0\leq\rho<\varepsilon\}\) of \((0,o)\) in \(\R^{\dim\mathcal S}\times C(L)\) with \(\mathcal G\cap(\operatorname{int}D\times B_\varepsilon(0))\).
	Since \(L\cong V_2(\R^h)\) and \(\overline{\Phi}(0,o)=0\), this proves the claimed homeomorphism of pointed germs.
\end{proof}

Let \(p\) be a prime number, and then the following finite \(p\)-group version is an immediate consequence of the local Smith theorem for a cyclic group of order \(p\) \cite[Theorem~20.1 and Proposition~20.2, pp.~409--410]{Bredon1997}.

\begin{theorem}[Local Smith theorem]\label{thm:smith}
	Let a finite \(p\)-group \(P\) act by homeomorphisms on a locally compact, finite-dimensional \(\mathbb Z_p\)-homology manifold \(Y\).
	Then every connected component of \(Y^P\), if nonempty, is a \(\mathbb Z_p\)-homology manifold, whose dimension may depend on the component.
\end{theorem}

\begin{proof}
	The case \(P\cong\mathbb Z_p\) is precisely the local Smith theorem cited above.
	For a general finite \(p\)-group, choose a central subgroup \(C\cong\mathbb Z_p\).
	Each connected component of \(Y^C\) is then a \(\mathbb Z_p\)-homology manifold.
	If such a component contains a point of \(Y^P\), it is preserved by the induced action of \(P/C\).
	The conclusion follows by induction on \(|P|\).
\end{proof}

We recall that a subset of a Euclidean space is semialgebraic if it is obtained from finitely many polynomial equalities and inequalities by finite unions, intersections, and complements.
A map between semialgebraic sets is semialgebraic if its graph is semialgebraic.
By a semialgebraic coordinate neighborhood of dimension \(m\), we mean a semialgebraic neighborhood equipped with a semialgebraic homeomorphism onto an open semialgebraic subset of \(\R^m\).

\begin{lemma}\label{lem:serre-local-homology}
	Let \(E\) and \(B\) be semialgebraic sets with \(E\) compact, and let \(\mathcal{p}:E\to B\) be a continuous semialgebraic map.
    Suppose that \(b\in B\) admits a semialgebraic coordinate neighborhood of dimension \(m\), and put \(F=\mathcal{p}^{-1}(b)\).
    If \(\mathcal{p}\) is a Serre fibration, then for every \(x\in F\) and every \(i\),
    \begin{equation}\label{eq:serre-local-homology}
        H_i(E,E\setminus\{x\};\Ztwo)
        \cong H_{i-m}(F,F\setminus\{x\};\Ztwo).
    \end{equation}
    In particular, if a neighborhood of \(x\) in \(E\) is an \(N\)-manifold, then a neighborhood of \(x\) in \(F\) is an \((N-m)\)-dimensional \(\Ztwo\)-homology manifold.
\end{lemma}

\begin{proof}
    Choose a closed semialgebraic coordinate ball \(D\) centered at \(b\), and put \(E_D=\mathcal{p}^{-1}(D)\).
    From the assumption that the map \(\mathcal p\) is continuous and semialgebraic, it follows that \(E_D\) is a compact semialgebraic set.
    Moreover, the fact that \(\mathcal{p}\) is a Serre fibration yields that the restriction \(\mathcal{p}_D:E_D\to D\) is also a Serre fibration.
    Since \(E_D\) and \(D\) are compact semialgebraic sets, we may triangulate each by a finite simplicial complex \cite[Theorem~5.43]{BasuPollackRoy2006}.
	Both spaces are therefore compact finite-dimensional metric absolute neighborhood retracts.
    By Ungar's Corollary~1
    \cite[pp.~549, 552]{Ungar1969},
    \(\mathcal{p}_D\) has the slicing structure property and is therefore a Hurewicz
    fibration.

    Fix \(x\in F\).
    Since \(D\) is metrizable, \(\mathcal{p}_D\) admits a regular lifting function \cite[Section~3, p.~957]{Hurewicz1955}.
    The radial contraction of \(D\) to \(b\) fixes \(b\), so Raymond's
    equivalence \cite[(2.2), pp.~44--45]{Raymond1965}, applied to
    \(\{x\}\subset F\), gives
    \[
        (E_D,E_D\setminus\{x\})
        \simeq \bigl(D\times F,(D\times F)\setminus\{(b,x)\}\bigr).
    \]
    The local homology of \(D\) at \(b\) is \(\Ztwo\) in degree \(m\)
    and zero otherwise.
	By the relative K\"unneth formula \cite[p.~276]{Hatcher2002}, we obtain
    \[
        H_i(E_D,E_D\setminus\{x\};\Ztwo) \cong H_{i-m}(F,F\setminus\{x\};\Ztwo).
    \]
	As \(E_D\) contains an open neighborhood of \(x\) in \(E\), \eqref{eq:serre-local-homology} follows by excision.

    If \(\Omega\) is an open \(N\)-manifold neighborhood of \(x\) in \(E\),
    applying \eqref{eq:serre-local-homology} at each \(y\in \Omega\cap F\)
    shows that \(\Omega\cap F\) has the local \(\Ztwo\)-homology of
    \(\mathbb R^{N-m}\) at every point.
\end{proof}

\section{Natural projections}\label{sec:projections}

In this paper, we use the Cayley--Dickson convention
\[
	\Oct=\Hq\oplus\Hq,
	\qquad
	(a,b)(c,d)=(ac-\overline d\,b,\,da+b\overline c),
	\qquad
	\overline{(a,b)}=(\overline a,-b).
\]
With the quaternionic units \(i,j,k\), the basis is given by
\[
	\begin{aligned}
		1&=(1,0),&
		e_1&=(i,0),&
		e_2&=(j,0),&
		e_3&=(k,0),\\
		e_4&=(0,1),&
		e_5&=(0,i),&
		e_6&=(0,j),&
		e_7&=(0,k).
	\end{aligned}
\]
Put \(e_0=1\), let \(L_\alpha\) denote coordinatewise left multiplication by \(e_\alpha\).
The operators \(L_1,\ldots,L_7\) are skew-symmetric and satisfy \(L_\alpha L_\beta+L_\beta L_\alpha=-2\delta_{\alpha\beta}I\).

Let \(\mathfrak h(s,\Oct)\) be the real vector space of Hermitian \(s\times s\) octonionic matrices.
The diagonal entries are real, and the entries above the diagonal are arbitrary octonions.
Thus \(c_s=\dim_{\R}\mathfrak h(s,\Oct)=s+8\binom{s}{2}=4s^2-3s\).
Write \(M_{s\times n}(\Oct)\) for the real vector space of \(s\times n\) matrices with octonionic entries.
Recall that the quadratic Gram map is defined by
\[
	\mathcal F_s\colon M_{s\times n}(\Oct)\longrightarrow\mathfrak h(s,\Oct),
	\qquad X\longmapsto XX^*-I_s.
\]
By \eqref{eq:stiefel-definition}, \(V_s(\Oct^n)=\mathcal F_s^{-1}(0)\).

We call a point \(X\in V_s(\Oct^n)\) regular if \(D\mathcal F_s|_X\) is surjective.
By the regular-value theorem, \(V_s(\Oct^n)\) is locally a smooth manifold of dimension \(D_s(n)=8ns-(4s^2-3s)\) near each regular point.

First, consider the case \(l\geq2\).
We deform the two-frame used in \cite[Theorem~1.1]{QianTangYan2022} to construct a path that admits no continuous lift from a prescribed point of the initial fiber.

\begin{proposition}\label{prop:path-obstruction}
	If \(2\leq l<k\leq n\), then there is a path in \(V_l(\Oct^n)\) and a point over its initial value from which no continuous lift exists.
	In particular, \(\pi_{k,l}^{n}\) is not a Serre fibration.
\end{proposition}

\begin{proof}
	For \(0\leq t\leq\frac12\), put \(\alpha_t=\sqrt{\frac{1+t}{2}}\) and \(\beta_t=\sqrt{\frac{1-t}{2}}\), and define
	\[
		A(t)=
		\begin{pmatrix}
			\alpha_t e_7&\beta_t e_3\\
			\beta_t e_2&-\alpha_t e_6
		\end{pmatrix}
        \in V_2(\Oct^2).
	\]
	The right-orthogonal complement of the rows of \(A(t)\) consists of the vectors \((x,y)\in\Oct^2\) satisfying \(\langle(x,y),a\rangle_{\Oct}=0\) for each row \(a\) of \(A(t)\).
	Note that \((x,y)A(t)^*=0\) gives
	\[
		\alpha_t xe_7=-\beta_t ye_3,
		\qquad
		\beta_t xe_2=\alpha_t ye_6.
	\]
	By multiplicativity of the octonionic norm, we have
	\[
		\begin{pmatrix}
			\alpha_t&-\beta_t\\
			-\beta_t&\alpha_t
		\end{pmatrix}
		\begin{pmatrix}|x|\\|y|\end{pmatrix}=0.
	\]
	The coefficient matrix has determinant \(\alpha_t^2-\beta_t^2=t\), so the complement is \(\{0\}\) for \(t>0\).
	By Remark~1.1(4) in \cite{QianTangYan2022}, at \(t=0\), the unit vector \(c_0=2^{-1/2}(1,e_4)\) is right-orthogonal to both rows of \(A(0)\).

	Put \(r=k-l\) and use column blocks of widths \(2,l-2,r-1,n-k+1\).
	Set
	\[
		B(t)=
		\begin{pmatrix}
			A(t)&0&0&0\\
			0&I_{l-2}&0&0
		\end{pmatrix},
		\qquad
		U_\circ=
		\begin{pmatrix}
			c_0&0&0&0\\
			0&0&I_{r-1}&0
		\end{pmatrix}.
	\]
	Then
	\[
		\begin{aligned}
			B(t)B(t)^*&=\operatorname{diag}\bigl(A(t)A(t)^*,I_{l-2}\bigr)=I_l,\\
			U_\circ U_\circ^*&=\operatorname{diag}\bigl(c_0c_0^*,I_{r-1}\bigr)=I_r,\\
			U_\circ B(0)^*&=\begin{pmatrix}c_0A(0)^*&0\\0&0\end{pmatrix}=0.
		\end{aligned}
	\]
	Thus \(B\) is a path in \(V_l(\Oct^n)\), and
	\[
		X_*=\begin{pmatrix}U_\circ\\ B(0)\end{pmatrix}\in V_k(\Oct^n),
		\qquad
		\pi_{k,l}^n(X_*)=B(0).
	\]

	Suppose that a continuous lift \(X(t)\) of \(B(t)\) starts at \(X_*\).
	Write \(U(t)\) for its first \(r\) rows, and let \(U_1(t)\) and \(U_2(t)\) be the blocks of \(U(t)\) in columns \(1,2\) and \(3,\ldots,l\), respectively.
	Since the projection retains the last \(l\) rows and the rows of \(X(t)\) are orthonormal, we have
	\[
		X(t)=
		\begin{pmatrix}
			U(t)\\
			B(t)
		\end{pmatrix},
		\qquad
		U(t)B(t)^*=
		\begin{pmatrix}
			U_1(t)A(t)^*&U_2(t)
		\end{pmatrix}
		=0.
	\]
	For \(t>0\), applying the preceding calculation to each row of \(U_1(t)\) gives \(U_1(t)=0\).
	By continuity, \(U_1(0)=0\), contrary to the prescribed first row \(c_0\neq0\).
	After a linear reparametrization to \([0,1]\), the path violates the Serre lifting property already for the disk \(D^0\).
\end{proof}

\begin{remark*}
	X.~F.~Yan wrote to us stating that he had also proved
	Proposition~\ref{prop:path-obstruction} in his preprint~\cite{Yan2026}.
\end{remark*}

We next consider the case \(l=1\).
The argument is based on the local homology of the fiber and Lemma~\ref{lem:serre-local-homology}.
We identify a point at which the fiber fails to be a local \(\Ztwo\)-homology manifold, contradicting the local homology forced by the Serre fibration hypothesis.
In \(\Oct^2\), put \(a_0=2^{-1/2}(e_2,-e_6)\) and \(b_0=2^{-1/2}(e_1,-e_5)\), and take \(c_0=2^{-1/2}(1,e_4)\) as above.
By \cite[Remark~1.2]{QianTangYan2022}, \((a_0,b_0,c_0)\in V_3(\Oct^2)\).
Fix \(d\geq1\) and append \(d\) zero coordinates to each of these vectors, retaining the same notation in \(\Oct^{d+2}\).
Define \(\Gamma(y)=2^{-1/2}(ye_4,y,0,\ldots,0)\).
The right-orthogonal complement of \(c_0\) is \(W_{c_0}=\Gamma(\Oct)\oplus\Oct^d\), with \(a_0=\Gamma(-e_6)\) and \(b_0=\Gamma(-e_5)\).
The failure of the octonionic inner product to reduce to the usual one on the \(\Gamma\)-summand is measured by
\[
	\beta(y,w)=\langle\Gamma(y),\Gamma(w)\rangle_{\Oct}
	=\frac12\bigl((ye_4)\overline{(we_4)}+y\overline w\bigr).
\]

\begin{proposition}\label{prop:basic-fiber}
	Let \(\mathcal E_d=(\pi_{3,1}^{d+2})^{-1}(c_0)\).
	Then there is a homeomorphism of germs of pairs
	\begin{equation}\label{eq:basic-fiber-germ}
		(\mathcal E_d,(a_0,b_0))
		\cong
		\bigl(\R^8\times C(V_2(\R^{8d})),(0,o)\bigr).
	\end{equation}
\end{proposition}

\begin{proof}
	Write
	\[
		y=y_0+\sum_{\alpha=1}^{7}y_\alpha e_\alpha,
		\qquad
		u=(y_1,y_2,y_3)^t,
		\qquad
		v=(y_5,y_6,y_7)^t.
	\]
	By the Cayley--Dickson formula, the real matrix of the map \(w\mapsto\beta(y,w)\) in the basis \(e_0,e_1,\ldots,e_7\) is given by
	\begin{equation}\label{eq:beta-matrix}
		M(y)=
		\begin{pmatrix}
			y_0&u^t&y_4&v^t\\
			u&-y_0I_3&v&-y_4I_3\\
			y_4&-v^t&-y_0&u^t\\
			v&y_4I_3&-u&-y_0I_3
		\end{pmatrix}.
	\end{equation}
	Put \(R=|y|^2\), \(R_0=y_0^2+y_4^2\), and \(H=M(y)^tM(y)\).
	Then, by \eqref{eq:beta-matrix}, we have
	\[
		(H-RI_8)(H-R_0I_8)=0,
		\qquad
		\operatorname{tr}H=4(R+R_0).
	\]
	For \(R\ne R_0\), the spectrum of \(H\) lies in \(\{R,R_0\}\).
	If \(R\) has multiplicity \(m\), the trace identity gives
	\[
		mR+(8-m)R_0=4(R+R_0).
	\]
	It means that \(m=4\).
    For \(R=R_0\), the symmetry of \(H\) and \((H-RI_8)^2=0\) give \(H=RI_8\). Consequently the two formulas
	\begin{gather*}
	\det(\lambda I_8-H)=(\lambda-R)^4(\lambda-R_0)^4,\\
	|\det M(y)|=\sqrt{\det H}=R^2R_0^2
	\end{gather*}
	hold for arbitrary \(y\).
	The region \(R_0>0\) has one connected component, so the sign of \(\det M\) there is the sign at \(e_0\). Substitution of \(e_0\) in the matrix gives \(\det M(e_0)=-1\).
	We get \(\det M(y)=-R^2R_0^2\) on this region and also on its complement, where both sides are zero.
	At a nonzero \(y\) on that complement, the four eigenvalues \(R\) give \(\operatorname{rank}H=\operatorname{rank}M(y)=4\).

    Set \(\Sigma=\{(y,w)\in S^7\times S^7:\beta(y,w)=0\}\).
	If \((y,w)\in\Sigma\), then \(w\) is a nonzero vector in \(\ker M(y)\), so \(y\) must lie in the \(5\)-sphere \(S^5=\{y\in S^7:y_0=y_4=0\}\).
	Conversely, since \(M(y)\) has constant rank \(4\) on \(S^5\), the kernels \(\ker M(y)\) form a smooth rank-\(4\) vector bundle over \(S^5\), and \(\Sigma\) is its unit sphere bundle.
	In particular, \(\Sigma\) is a smooth \(8\)-dimensional submanifold of \(S^7\times S^7\) containing \((y_*,w_*)=(-e_6,-e_5)\).

    Writing \(\eta=\sum_{\alpha=0}^{7}\eta_\alpha e_\alpha\) and \(\theta=\sum_{\alpha=0}^{7}\theta_\alpha e_\alpha\), differentiation of \(\beta\) at \((y_*,w_*)\) via \eqref{eq:beta-matrix} yields
	\[
	\begin{split}
		D\beta_{(y_*,w_*)}(\eta,\theta)
		&=(-\eta_5-\theta_6)e_0+\eta_4e_1-\theta_4e_2\\
		&\quad+(-\eta_1+\theta_2)e_4+\eta_0e_5-\theta_0e_6.
	\end{split}
	\]
	In particular, \(D\beta_{(y_*,w_*)}\) has rank \(6\).

	From the two norm conditions and the orthogonality condition, we define
	\[
		\begin{aligned}
			G_d:\Oct\oplus\Oct^d\oplus\Oct\oplus\Oct^d&\longrightarrow\R^2\oplus\Oct,\\
			G_d(y,z,w,t)&=
			\left(
			\begin{array}{c}
				|y|^2+\|z\|^2-1\\
				|w|^2+\|t\|^2-1\\
				\beta(y,w)+\displaystyle\sum_{\mu=1}^{d}z_\mu\overline{t_\mu}
			\end{array}
			\right).
		\end{aligned}
	\]
    Then, we know that \(\mathcal E_d\) is identified with \(G_d^{-1}(0)\).
    Now we consider \(\mathcal S=\Sigma\times\{(0,0)\}\).
	Let \(W\) be the common zero set near \((y_*,0,w_*,0)\) of the two norm components of \(G_d\) and the coefficients of \(e_0,e_1,e_2,e_4,e_5,e_6\) in its octonionic component.
	In this order, the Jacobian of these eight functions at \((y_*,0,w_*,0)\) with respect to \((y_6,w_5,y_5,y_4,w_4,y_1,y_0,w_0)\) is \(\operatorname{diag}(-2,-2,-1,1,-1,-1,1,-1)\).
	Its determinant is \(4\), so the implicit function theorem gives local coordinates \((u,z,t)\) on \(W\) consisting of the remaining eight coordinates of \(y,w\) together with \(z,t\).
	The \(e_3\)- and \(e_7\)-components have zero differential at \((y_*,0,w_*,0)\), so \(DG_d(y_*,0,w_*,0)\) has rank \(8\), with cokernel represented by \(e_3,e_7\).
	The slice \(z=t=0\) in \(W\) contains \(\mathcal S\) and has the same dimension eight, so the two agree near \((y_*,0,w_*,0)\).

	For \(p\in\mathcal S\) near \((y_*,0,w_*,0)\), the map \(G_d\) vanishes on \(\mathcal S\) and its derivatives in the \(z,t\)-directions vanish at \(z=t=0\).
	Hence
	\[
		T_p\mathcal S\oplus\Oct^d\oplus\Oct^d
		\subseteq \ker DG_d(p)\subseteq T_pW.
	\]
	Since \(T_p\mathcal S\oplus\Oct^d\oplus\Oct^d\) and \(T_pW\) have the same real dimension \(8+16d\), \(\ker DG_d(p)=T_pW\).
	Thus the restriction \(g=(g_3,g_7)\) of the remaining two components to \(W\) satisfies \(Dg(p)=0\) on \(T_pW\) for every such \(p\).

	Set \(p_*=(y_*,0,w_*,0)\).
    On \(W\), the \(e_\alpha\)-component of \(G_d\) (\(\alpha\in\{3,7\}\)) is
    \[
	g_\alpha=\langle\beta(y,w),e_\alpha\rangle+\sum_{\mu=1}^{d}\langle z_\mu\overline{t_\mu},e_\alpha\rangle,
    \]
    where \(\langle\cdot,\cdot\rangle\) denotes the standard real inner product and the solved \((y,w)\)-coordinates are smooth functions of the local coordinates \((u,z,t)\) on \(W\).
    At \(p_*\), the solved \((y,w)\)-coordinates have vanishing \((z,t)\)-differentials (since the \((z,t)\)-coordinate subspace lies in \(T_{p_*}W\)), while the \(e_3\)- and \(e_7\)-components of \(\beta\) have vanishing differentials at \((y_*,w_*)\).
    By the second-order chain rule, the \((z,t)\)-Hessian of \(\langle\beta(y,w),e_\alpha\rangle\) on \(W\) vanishes at \(p_*\), so the \((z,t)\)-Hessian of \(g_\alpha\) at \(p_*\) coincides with that of the quadratic form
    \[
	Q_\alpha(z,t)=\sum_{\mu=1}^{d}\langle z_\mu\overline{t_\mu},e_\alpha\rangle.
    \]
    Let \(L_\alpha:\Oct\to\Oct\) denote left multiplication by \(e_\alpha\).
    Using \(\langle xy,w\rangle=\langle x,w\bar y\rangle\) and the skew-symmetry \(L_\alpha^t=-L_\alpha\) (since \(e_\alpha\) is purely imaginary), we obtain for \(\alpha\in\{3,7\}\)
    \[
	\langle z_\mu\overline{t_\mu},e_\alpha\rangle
	=\langle z_\mu,e_\alpha t_\mu\rangle
	=-\langle L_\alpha z_\mu,t_\mu\rangle.
    \]
    Let \(J_\alpha=-L_\alpha\) act componentwise on \(\Oct^d\cong\R^{8d}\).
    Then \(J_\alpha\) is skew-symmetric (\(J_\alpha^t=-J_\alpha\)) and
    \[
	Q_\alpha(z,t)=\langle J_\alpha z,t\rangle
	=\frac12\begin{pmatrix}z^t & t^t\end{pmatrix} P_\alpha \begin{pmatrix}z\\ t\end{pmatrix},
	\qquad
	P_\alpha=\begin{pmatrix}0&-J_\alpha\\J_\alpha&0\end{pmatrix},
    \]
    so \(P_\alpha\) is symmetric and equals the \((z,t)\)-Hessian matrix of \(g_\alpha\) at \(p_*\).
    By left alternativity of \(\Oct\) together with \(e_3^2=e_7^2=-1\) and \(e_3e_7+e_7e_3=0\), the operators \(J_3,J_7\) satisfy the Clifford relations \(J_3^2=J_7^2=-I_{8d}\) and \(J_3J_7+J_7J_3=0\), whence
    \[
	P_3^2=P_7^2=I_{16d},
	\qquad
	P_3P_7+P_7P_3=0.
    \]
    Centering the local coordinates \((u,z,t)\) on \(W\) at \(p_*\), the homeomorphism~\eqref{eq:basic-fiber-germ} now follows directly from Lemma~\ref{lem:conic} with \(\dim\mathcal S=8\) and \(h=8d\geq 2\).
    \end{proof}

\begin{proof}[Proof of Theorem~\ref{thm:main}(1)]
	For \(l\geq2\), use Proposition~\ref{prop:path-obstruction}. We now take \(l=1\) and \(3\leq k\leq n\), with \(q=k-3\), \(d=n-k+1\). Insert a block of \(q\) columns after the first two columns, so that \(W_{c_0}=\Gamma(\Oct)\oplus\Oct^q\oplus\Oct^d\), and let \(\varepsilon_j\) be the standard row of middle column \(j\). The fiber \(F_{k,n}=(\pi_{k,1}^n)^{-1}(c_0)\) has the point \(X_{q,d}=(a_0,b_0,\varepsilon_1,\ldots,\varepsilon_q)\), written without the last row.

	The full matrix is \(C_{k,n}=(a_0,b_0,\varepsilon_1,\ldots,\varepsilon_q,c_0)\). For \(q=0\) this is \(C_{3,d+2}=(a_0,b_0,c_0)\in V_3(\Oct^{d+2})\). This triple is regular for \(\mathcal F_3\) by \cite[Theorem~1.2 and Remark~1.1(4)]{QianTangYan2022}, as the defining functions there differ from its real components only in order and signs.

	If \(q>0\), place the third member of the triple in row three and move the middle columns to the end. The matrix is then \(C_{3,d+2}\oplus I_q\).
    Direct use of \(D\mathcal F_s|_X(H)=HX^*+XH^*\) gives
	\[
	D\mathcal F_k\big|_{C_{3,d+2}\oplus I_q}
	\begin{pmatrix}H_{11}&H_{12}\\0&H_{22}\end{pmatrix}
	=\begin{pmatrix}D\mathcal F_3|_{C_{3,d+2}}(H_{11})&H_{12}\\H_{12}^*&H_{22}+H_{22}^*\end{pmatrix}.
	\]
		To prove surjectivity at \(C_{3,d+2}\oplus I_q\), let \(Y\in\mathfrak h(k,\Oct)\) be arbitrary and write
	\[
		Y=\begin{pmatrix} A & B \\ B^* & S \end{pmatrix},
		\qquad A\in\mathfrak h(3,\Oct),\quad B\in M_{3\times q}(\Oct),\quad S\in\mathfrak h(q,\Oct).
	\]
	Since \(C_{3,d+2}\) is regular for \(\mathcal F_3\), we may choose \(H_{11}\) such that \(D\mathcal F_3|_{C_{3,d+2}}(H_{11})=A\).
	Take \(H_{12}=B\), \(H_{21}=0\), and \(H_{22}=\frac{1}{2}S\).
	Then \(H_{22}+H_{22}^*=S\) because \(S\) is Hermitian, and the block formula gives \(D\mathcal F_k|_{C_{3,d+2}\oplus I_q}(H)=Y\).
	Thus \(C_{3,d+2}\oplus I_q\) is a regular point of \(\mathcal F_k\).
	The row and column permutations used above preserve regularity \cite[Proposition~4.1]{QianTangYan2022}, so the original frame \(C_{k,n}\) is regular as well.

	Let \(\tau_j\) change signs in row \(j+2\) and in the \(j\)-th middle column. Its column operation does not affect any row product and its row operation preserves the Gram identity. This gives an action of \(P\cong(\mathbb Z_2)^q\), since the signs on the first row of a matrix record which \(\tau_j\) were used. For a fixed matrix, an entry in middle column \(j\) vanishes off row \(j+2\). In that row all entries apart from middle entry \(j\) vanish. Consequently the first two rows lie in \(\Gamma(\Oct)\oplus\Oct^d\) and give \(\mathcal E_d\). Row \(j+2\) is specified by its surviving unit octonion. These entries are independent as the corresponding rows have disjoint supports. Hence
	\[
	F_{k,n}^{P}\cong\mathcal E_d\times(S^7)^q.
	\]

	The first factor has the germ in Proposition~\ref{prop:basic-fiber}.
    Hence the local model for the fixed-point set at \(X_{q,d}\) is \(\R^{8+7q}\times C(V_2(\R^{8d}))\).
    The cohomology in \cite[Proposition~2.1 and Corollary~2.2]{CadekMimuraVanzura2003} and the universal coefficient theorem over \(\Ztwo\) give
	\[
	\widetilde H_i(V_2(\R^{8d});\Ztwo)=
	\begin{cases}
	\Ztwo,&i\in\{8d-2,8d-1,16d-3\},\\
	0,&\text{otherwise}.
	\end{cases}
	\]

	Suppose \(\pi_{k,1}^n\) were a Serre fibration.
    The total space is  compact real algebraic  and the map is polynomial.
    The base \(V_1(\Oct^n)=S^{8n-1}\) has a semialgebraic chart at \(c_0\).
    At the regular point \(C_{k,n}\), Lemma~\ref{lem:serre-local-homology} gives an open \(\Ztwo\)-homology manifold neighborhood \(V\subset F_{k,n}\) of \(X_{q,d}\) of dimension \(D_k(n)-(8n-1)\).

	The point \(X_{q,d}\) lies in the invariant open set \(V_P=\bigcap_{g\in P}gV\).
    The component through \(X_{q,d}\) of \(V_P^P=V_P\cap F_{k,n}^P\) is a \(\Ztwo\)-homology manifold by the local Smith theorem.
    For \(q=0\), this is just the corresponding component of \(V\).
    The component contains a connected open neighborhood of \(X_{q,d}\) in the fixed germ.

	The cone is contractible and its puncture retracts onto the link, so the exact sequence of its pair shifts degrees by one.
    The two open products obtained by puncturing one factor at a time cover the complement of the marked point.
    Excision theorem and relative K\"unneth formula give
	\[
	H_i(F_{k,n}^P,F_{k,n}^P\setminus\{X_{q,d}\};\Ztwo)
	\cong\widetilde H_{i-(9+7q)}(V_2(\R^{8d});\Ztwo),
	\]
	with Euclidean shift \(8+7q\).
    The three nonzero local \(\Ztwo\)-homology groups are \(\Ztwo\) in degrees \(8d+7q+7,8d+7q+8,16d+7q+6\).
    Thus the germ is not a \(\Ztwo\)-homology manifold, a contradiction.

	Finally, \(\pi_{2,1}^n\) is a smooth sphere bundle by \cite{James1958}. It is a Serre fibration because every locally trivial topological fiber bundle has that property \cite[Proposition~4.48]{Hatcher2002}.
    It follows also that all the excluded projections fail to be locally trivial topological fiber bundles.
\end{proof}

\section{Topological singularities of \texorpdfstring{\(V_k(\mathbb O^n)\)}{VkOn}}\label{sec:manifolds}

In this section, we study the manifold structure of the octonionic Stiefel spaces. Although $0$ is a critical value of the Gram map, $V_k(\Oct^n)$ may still admit a manifold structure.
We instead construct an elementary abelian 2-group whose fixed-point set has a local crossing singularity.

For \(x=(a,b)\in\Hq\oplus\Hq \cong \Oct \), define
\[
\alpha_1(a,b)=\bigl(e_1a(-e_1),e_1b(-e_1)\bigr),
\qquad
\alpha_2(a,b)=\bigl(e_2a(-e_2),e_2b(-e_2)\bigr).
\]
For each basis element \(e_i \in \Oct \), we have \(\alpha_1(e_i)=\pm e_i\) and \(\alpha_2(e_i)=\pm e_i\). Their signs on the standard basis are
\[
\begin{array}{c|rrrrrrrr}
	&1&e_1&e_2&e_3&e_4&e_5&e_6&e_7\\ \hline
	\alpha_1&+&+&-&-&+&+&-&-\\
	\alpha_2&+&-&+&-&+&-&+&-
\end{array},
\]
so the two automorphisms commute.

Define four real orthogonal matrices
\[
J=
\begin{pmatrix}
	0&-I_2\\
	I_2&0
\end{pmatrix},
\qquad
D_1=\operatorname{diag}(-1,1,-1,1),
\]
\[
D_2=\operatorname{diag}(-1,1,1,-1),
\qquad
E_2=\operatorname{diag}(1,1,-1,-1),
\]
and let \(\alpha_1,\alpha_2\) act entrywise on octonionic matrices.
For \(X \in M_{4\times 4}(\Oct)\), set
\[
\gamma_0(X)=JXJ^t,
\qquad
\gamma_1(X)=D_1\alpha_1(X),
\qquad
\gamma_2(X)=D_2\alpha_2(X)E_2.
\]

\begin{proposition}\label{prop:fixed-crossing}
	The maps \(\gamma_0,\gamma_1,\gamma_2\) are independent commuting involutions that preserve \(V_4(\Oct^4)\) and generate \(G\cong(\mathbb Z_2)^3\).
	Let \(Z=V_4(\Oct^4)^G\). Then there exists an open neighborhood \(U \subset Z\) of a point \(X_{0} \) such that
	\begin{equation}\label{eq:crossing-germ}
		(U,X_{0})\cong\left(\R^5\times\{(\vartheta_1,\varpi)\in\R^2:\vartheta_1\varpi=0\},0\right).
	\end{equation}
\end{proposition}

\begin{proof}
	For any \(4 \times 4\) real orthogonal matrices \(D,E\) and octonion automorphism \(\alpha\), we have
	\[
	(D\alpha(X)E)(D\alpha(X)E)^*
	=D\alpha(XX^*)D^t.
	\]
	This identity shows that if \(XX^*=I_4\), then \(\gamma_r(X)\gamma_r(X)^*=I_4\).
	The equalities \(\alpha_1^2=\alpha_2^2=\id\), \(D_1^2=D_2^2=E_2^2=I_4\), and \(J^2=-I_4\) show that \(\{\gamma_r\}\)  are involutions.
	The relations \(JD_1=D_1J\), \(JD_2=-D_2J\), and \(E_2J^t=-J^tE_2\), together with \(\alpha_1\alpha_2=\alpha_2\alpha_1\), show that \(\{\gamma_r\}\)  commute mutually.
	For the real matrix units, \(\gamma_1\) and \(\gamma_2\) have respective signs \((-1,-1)\) on \(E_{11}\) and \((-1,+1)\) on \(E_{13}\).
	Consequently, a relation
\(\gamma_1^a\gamma_2^b=\id\) with
\(a,b\in\{0,1\}\) first implies \(a=0\)
from \(E_{13}\) and then \(b=0\) from \(E_{11}\).
	No product of \(\gamma_1,\gamma_2\) moves the support of \(E_{11}\), whereas \(\gamma_0(E_{11})=E_{33}\).
	Thus the generators are independent and \(G\cong(\mathbb Z_2)^3\).
	
	First we calculate $M_{4\times 4}(\Oct)^G$. Set \(\Cio=\Span_{\R}\{1, {e_4}\}\), which is an associative copy of \(\mathbb C\). By direct calculation of the three fixed-point equations \(\gamma_r(X)=X\) for \(r=0,1,2\), writing \(X\) in \(2\times 2\) blocks, we have
	\begin{equation}\label{eq:fixed-form}
		X=
		\begin{pmatrix}
			P&Q\\
			-Q&P
		\end{pmatrix},
		\qquad
		P=
		\begin{pmatrix}
			e_3a&e_3b\\
			c&d
		\end{pmatrix},
		\qquad
		Q=
		\begin{pmatrix}
			e_2p&e_2q\\
			e_1r&e_1s
		\end{pmatrix},
	\end{equation}
	where \(a,b,c,d,p,q,r,s\in\Cio\).

	Next we determine $V_4(\Oct^4)^G$. For \(X\) in \eqref{eq:fixed-form}, define
	\[
	\begin{aligned}
		&N_1=|a|^2+|b|^2+|p|^2+|q|^2-1,
		&&N_2=|c|^2+|d|^2+|r|^2+|s|^2-1,\\
		&z_0=a\overline c+b\overline d+\overline{pr}+\overline{qs},
		&&z_1=ap+bq,\\
		&z_2=c\overline r+d\overline s,
		&&z_3=ar+bs+c\overline p+d\overline q.
	\end{aligned}
	\]
Then we obtain
	\[
	XX^*-I_4=
	\begin{pmatrix}
		N_1&e_3z_0&-2e_1\overline{z_1}&e_2\overline{z_3}\\
		\overline{e_3z_0}&N_2&e_2\overline{z_3}&2e_1\overline{z_2}\\
		\overline{-2e_1\overline{z_1}}&\overline{e_2\overline{z_3}}&N_1&e_3z_0\\
		\overline{e_2\overline{z_3}}&\overline{2e_1\overline{z_2}}&\overline{e_3z_0}&N_2
	\end{pmatrix}.
	\]
	For example, its \((1,2)\)-entry is
	\[
	\begin{aligned}
		(e_3a)\overline c+(e_3b)\overline d+(e_2p)\overline{e_1r}+(e_2q)\overline{e_1s}
		=e_3\bigl(a\overline c+b\overline d+\overline{pr}+\overline{qs}\bigr),
	\end{aligned}
	\]
	and the other displayed entries follow from the same  multiplication rule.
	Left multiplication by a unit is injective, so \(XX^*=I_4\) is equivalent to the system
	\begin{equation}\label{eq:fixed-system}
		N_1=N_2=0,
		\qquad
		z_0=z_1=z_2=z_3=0.
	\end{equation}
	
	Choose
	\[
	X_{0}=
	\begin{pmatrix}
		P_{0}&Q_{0}\\
		-Q_{0}&P_{0}
	\end{pmatrix},
	\qquad
	P_{0}=\frac{3}{5\sqrt2}
	\begin{pmatrix}
		e_7&e_3\\
		1&e_4
	\end{pmatrix},
	\qquad
	Q_{0}=\frac{4}{5\sqrt2}
	\begin{pmatrix}
		e_2&-e_6\\
		e_1&-e_5
	\end{pmatrix}.
	\]
	The equations in \eqref{eq:fixed-system} hold at \(X_{0}\), so \(X_{0}\in Z\).
	
	We now solve \eqref{eq:fixed-system} on a sufficiently small neighborhood \(U\) of \(X_0\).
	Write \(u=(a,b)\) and \(v=(c,d)\), both of which are nonzero in \(U\).
	Since \(\Cio\) is a field, the equations \(z_1=z_2=0\) have the unique form \((p,q)=\lambda(-b,a)\) and \((r,s)=\mu(-\overline d,\overline c)\) for \(\lambda,\mu\in\Cio\).
	At \(X_{0}\), one has \(\lambda_{0}=-\frac43\) and \(\mu_{0}=-\frac43 {e_4}\).
	
	Set \(S=\langle u,v\rangle_{\Oct}=a\overline c+b\overline d\).
	Substituting into \(z_0=0\), we obtain \(S+\overline{\lambda\mu S}=0\).
	For \(\rho\in\Cio\), define the real-linear operator \(\mathcal T_\rho:\Cio\to\Cio\) by
\(\mathcal T_\rho(z)=z+\rho\overline z\). In the basis \(1,e_4\), its matrix is
	\[
	\begin{pmatrix}
		1+\operatorname{Re}\rho&\operatorname{Im}\rho\\
		\operatorname{Im}\rho&1-\operatorname{Re}\rho
	\end{pmatrix},
	\]
	and \(\det_{\R}\mathcal T_\rho=1-|\rho|^2\).
	Here \(\rho=\overline{\lambda\mu}\), and \(|\lambda_{0}\mu_{0}|=\frac{16}{9}\), so \(\mathcal T_\rho\) is invertible in \(U\).
	The equation \(z_0=0\) is therefore equivalent to \(S=0\).
	
	The Hermitian orthogonal complement of \(u\in\Cio^2\setminus\{0\}\) is the complex line spanned by \((-\overline b,\overline a)\).
	Hence \(v=\nu(-\overline b,\overline a)\) for a unique \(\nu\in\Cio^\times\), with \(\nu_{0}=-1\).
	The two norm equations \(N_1,N_2\) become
	\[
	(1+|\lambda|^2)\|u\|^2=1,
	\qquad
	(1+|\mu|^2)|\nu|^2\|u\|^2=1,
	\]
	and therefore determine
	\begin{equation}\label{eq:fixed-preparameters}
		\|u\|^2=\frac{1}{1+|\lambda|^2},
		\qquad
		|\nu|^2=\frac{1+|\lambda|^2}{1+|\mu|^2}.
	\end{equation}

	Before we impose \(z_3=0\), \eqref{eq:fixed-preparameters} provides the smooth parameters \(\widehat u=\frac{u}{\|u\|}\in S^3\), \(\lambda,\mu\in\Cio\), and \(\omega=\frac{\nu}{|\nu|}\in S^1\).
	This parameter space has real dimension \(3+2+2+1=8\).
	
	Define \(\Delta=b\overline c-a\overline d\) and \(\tau=a^2+b^2\). Then we have \(\Delta=-\overline\nu\,\tau\).
	Moreover,
	\[
	\begin{aligned}
		z_3
		&=\mu(-a\overline d+b\overline c)
		+\overline\lambda(-c\overline b+d\overline a)\\
		&=\mu\Delta-\overline\lambda\,\overline\Delta\\
		&=-\mu\overline\nu\,\tau+\overline\lambda\nu\,\overline\tau.
	\end{aligned}
	\]
	The last equation can be written as
	\begin{equation}\label{eq:fixed-remaining}
		-A\tau+B\overline\tau=0,
		\qquad
		A=\mu\overline\nu,
		\qquad
		B=\overline\lambda\nu.
	\end{equation}
	At \(X_{0}\), \(A_{0}=\frac43 {e_4}\), \(B_{0}=\frac43\), and \(|A_{0}|=|B_{0}|\neq0\).
	
	Since \(A\) and \(B\) stay nonzero, choose a smooth local phase \(\phi\) satisfying
	\[
	e^{2 {e_4}\phi}=\frac{B}{|B|}\overline{\left(\frac{A}{|A|}\right)}.
	\]
	Such a phase exists because we can choose a smooth square root on a sufficiently small arc of \(S^1\).
	At \(X_0\), the right-hand side is \(-e_4\), so we choose the branch for which \(\phi(X_0)=-\pi/4\).
	Write \(\tau=e^{ {e_4}\phi}(\vartheta_1+ {e_4} \vartheta_2)\) with \(\vartheta_1,\vartheta_2\in\R\).
	Since the two coefficients \(Ae^{ {e_4}\phi}\) and \(Be^{- {e_4}\phi}\)  have the same unit complex factor,  \eqref{eq:fixed-remaining} is equivalent to
	\[
	(|B|-|A|)\vartheta_1=0,
	\qquad
	(|A|+|B|)\vartheta_2=0.
	\]
	The second coefficient is positive, and \(|A|-|B|=|\nu|(|\mu|-|\lambda|)\).
	Hence the remaining equations reduce to
	\[
	\vartheta_2=0,
	\qquad
	\vartheta_1\varpi=0,
	\qquad
	\varpi=|\mu|-|\lambda|.
	\]

We next show that \(\vartheta_1,\vartheta_2,\varpi\) are three independent coordinate functions. On \(S^3\), write \(\widehat u=(\widehat a,\widehat b)\) and set
\[
	W_+=\frac{\widehat b+ {e_4}\widehat a}{\sqrt2},
	\qquad
	W_-=\frac{\widehat b- {e_4}\widehat a}{\sqrt2}.
\]
Then \(|W_+|^2+|W_-|^2=1\), and at \(X_0\), \((W_+,W_-)=(0,1)\). Write \(W_+=\xi_1+ {e_4}\xi_2\) and \(W_-=h e^{ {e_4}t_5}\), with \(h=\sqrt{1-\xi_1^2-\xi_2^2}\). Let \(L=4/3\) and define
\[
	t_1+ {e_4}t_2=\lambda+L,\qquad
	t_3=\arg(\mu/\mu_0),\qquad
	t_4=\arg(-\omega),\qquad
	\sigma=|\mu|-L,
\]
where \(\arg\) is the smooth branch near \(1\) with \(\arg(1)=0\). Since \(W_-(X_0)=1\), its argument \(t_5=\arg W_-\) is smooth
near \(X_0\). Once \(\xi_1,\xi_2\) are given, \(W_+\) is fixed
and the sphere equation determines the modulus of \(W_-\).
The angle \(t_5\) then determines \(W_-\) itself. We recover
\(\widehat u=(\widehat a,\widehat b)\) by
\[
    \widehat a=\frac{e_4(W_--W_+)}{\sqrt2},
    \qquad
    \widehat b=\frac{W_-+W_+}{\sqrt2}.
\]
The remaining parameters are recovered by
\[
    \lambda=-L+t_1+e_4t_2,\qquad
    \mu=-e_4(L+\sigma)e^{e_4t_3},\qquad
    \omega=-e^{e_4t_4}.
\]
These formulas give a smooth local inverse. Hence
\((t_1,\ldots,t_5,\xi_1,\xi_2,\sigma)\) form a system of real
coordinates centered at \(X_0\) replacing \((\widehat u,\lambda,\mu,\omega)\).
Set \(D=\|u\|^2=(1+|\lambda|^2)^{-1}\) and \(\zeta=t_5-\phi\). Since \(\tau=2DW_-W_+\) and \(\vartheta_1+ {e_4}\vartheta_2=e^{- {e_4}\phi}\tau\), we obtain
\[
\begin{aligned}
	\vartheta_1&=2Dh\bigl(\xi_1\cos\zeta-\xi_2\sin\zeta\bigr),\\
	\vartheta_2&=2Dh\bigl(\xi_1\sin\zeta+\xi_2\cos\zeta\bigr),\\
	\varpi&=L+\sigma-\sqrt{(-L+t_1)^2+t_2^2}.
\end{aligned}
\]
At \(X_0\), \(h=1\), \(D=9/25\), \(\zeta=\pi/4\), and \(\xi_1=\xi_2=0\). Setting \(k_0=9\sqrt2/25\), the differentials are
\[
	d\vartheta_1=k_0(d\xi_1-d\xi_2),\qquad
	d\vartheta_2=k_0(d\xi_1+d\xi_2),\qquad
	d\varpi=dt_1+d\sigma.
\]
With columns indexed by \((t_1,\ldots,t_5,\xi_1,\xi_2,\sigma)\), the Jacobian of \((t_1,\ldots,t_5,\vartheta_1,\vartheta_2,\varpi)\) at \(X_0\) has determinant \(2k_0^2=\frac{324}{625}\neq0\).

By the inverse function theorem, \((t_1,\ldots,t_5,\vartheta_1,\vartheta_2,\varpi)\) form local coordinates near \(X_0\).
In these coordinates, \(Z\) is given by \(\vartheta_2=0\) and \(\vartheta_1\varpi=0\), with \(t_1,\ldots,t_5\) free.
This proves \eqref{eq:crossing-germ}.
\end{proof}

\begin{proof}[Proof of Theorem~\ref{thm:main}(2)]
	Suppose first that \(V_4(\Oct^4)\) were a \(\Ztwo\)-homology manifold.
	The group \(G\) in Proposition~\ref{prop:fixed-crossing} is a finite \(2\)-group, so Theorem~\ref{thm:smith} would make \(X_{0}\)'s neighborhood  \(U\subset Z=V_4(\Oct^4)^G\) a \(\Ztwo\)-homology manifold.
	By \eqref{eq:crossing-germ}, the local homology at \(X_0\) can be identified with that at the origin of \(\R^5\times C_\times\), where
	\[
		C_\times=\{(\vartheta_1,\varpi)\in\R^2:\vartheta_1\varpi=0\}.
	\]
	The cross \(C_\times\) is contractible, and deleting the origin leaves four rays.
	The long exact sequence of the pair gives \(H_1(C_\times,C_\times\setminus\{0\};\Ztwo)\cong(\Ztwo)^3\).
	The \(\R^5\) factor shifts the degree by \(5\) in the relative K\"unneth formula, so
	\[
		H_6(U,U\setminus\{X_0\};\Ztwo)\cong(\Ztwo)^3.
	\]
	This rank-three group contradicts the local \(\Ztwo\)-homology manifold condition at \(X_0\).
	Therefore \(V_4(\Oct^4)\) is not a \(\Ztwo\)-homology manifold.
	
	When \(n\geq k\geq4\),
	choose \(H=(\mathbb Z_2)^r\) with \(2^r\geq k-2\), so its real character group contains the trivial character and \(2^r-1\geq k-3\) distinct nontrivial  characters.
Choose the trivial character \(\chi_1\) and different nontrivial characters \(\chi_5,\ldots,\chi_k, \chi_{k+1}\). For \(h\in H\), define the \(k\times k\) diagonal matrix
\[
	D(h)=\operatorname{diag}\bigl(\chi_1(h),\chi_1(h),\chi_1(h),\chi_1(h),\chi_5(h),\ldots,\chi_k(h)\bigr)
\]
and the \(n\times n\) diagonal matrix
\[
	\widetilde D(h)=\operatorname{diag}\bigl(
	\chi_1(h),\chi_1(h),\chi_1(h),\chi_1(h),\chi_5(h),\ldots,\chi_k(h),
	\chi_{k+1}(h),\ldots,\chi_{k+1}(h)\bigr),
\]
where the last \(n-k\) entries are all \(\chi_{k+1}(h)\). We define
\[
	h\cdot X=D(h)\,X\,\widetilde D(h).
\]
	For any two rows \(x_i,x_\ell\) with
\(1\leq i,\ell\leq k\), one has
	\[
	\begin{aligned}
		\langle h\cdot x_i,h\cdot x_\ell\rangle_{\Oct}
		&=\chi_i(h)\chi_\ell(h)
		\sum_{j=1}^{n}X_{ij}\overline{X_{\ell j}}\\
		&=\chi_i(h)\chi_\ell(h)\delta_{i\ell}
		=\delta_{i\ell},
	\end{aligned}
	\]
	 where \(\chi_2=\chi_3=\chi_4=\chi_1\). Therefore this induces an action of \(H\) on \(V_k(\Oct^n)\).
	
	A non-zero entry \(X_{ij}\) is fixed by all \(g\in H\) exactly when the real character assigned to its row agrees with that assigned to its column.
	The fixed matrices therefore have an arbitrary upper-left \(4\)-by-\(4\) block, one free octonion in each diagonal position \((i,i)\) for \(5\leq i\leq k\), and zeros elsewhere.
	From the Gram equations we obtain the product decomposition
	\[
	V_k(\Oct^n)^H\cong V_4(\Oct^4)\times(S^7)^{k-4}.
	\]
	Under this identification, let the group \(G\) from Proposition~\ref{prop:fixed-crossing} act on the \(V_4(\Oct^4)\)-factor and trivially on the sphere factors.
	Its fixed-point set is \(Z\times(S^7)^{k-4}\), where \(Z=V_4(\Oct^4)^G\). Choose arbitrary unit octonions \(u_5,\ldots,u_k\in S^7\).
	At \((X_{0},u_5,\ldots,u_k)\), this second fixed-point set has the germ \(\R^{5+7(k-4)}\times\{(\vartheta_1,\varpi)\in\R^2:\vartheta_1\varpi=0\}\).
	The \((S^7)^{k-4}\) factor shifts the rank-three local $\Ztwo$-homology group at \(X_0\) to degree \(6+7(k-4)\).
	Suppose \(V_k(\Oct^n)\) were a \(\Ztwo\)-homology manifold. We apply Theorem~\ref{thm:smith} first to \(H\), and then to \(G\) on the component containing the displayed point. Then this second fixed-point set would  be a \(\Ztwo\)-homology manifold.
	The rank-three local $\Ztwo$-homology group leads to a contradiction.
	Hence no \(V_k(\Oct^n)\) with \(n\geq k\geq4\) is a \(\Ztwo\)-homology manifold.
	
	For \(k=1\), \(V_1(\Oct^n)=S^{8n-1}\).
	For \(k=2\), \(V_2(\Oct^n)\) is an \(S^{8n-9}\)-bundle over \(S^{8n-1}\).
	For \(k=3\), Qian, Tang and Yan proved that \(V_3(\Oct^n)\) is a smooth manifold of dimension \(3(8n-9)\) \cite[Theorem~1.2 and Corollary~1.1]{QianTangYan2022}.

    Now, the proof is completed.
\end{proof}

\begin{remark}
	In fact, there exists no neighborhood \(W \subset V_4(\Oct^4)\) of \(X_0\) with \(W\cong \R^{76}\). If not, then take
	\[
	U=\bigcap_{g\in G}g(W).
	\]
    Moreover, \(U\) is an open $G$-invariant subset of \(W\) with manifold structure. Applying the same argument as in the proof of Theorem~\ref{thm:main}(2) to \(U\) leads to a contradiction.
\end{remark}

\begin{remark}\label{rem:scope}
	The restriction \(k\leq n\) belongs to the formulation of the two questions considered by James.
	The nonassociativity of octonions permits nonempty spaces outside this range. For instance, \(V_4(\Oct^2)\) and \(V_4(\Oct^3)\) are nonempty \cite[Remark~1.2]{QianTangYan2022}.
    In fact, the space \(V_4(\Oct^2)\) is a smooth embedded submanifold of \(M_{4\times 2}(\Oct)\) and is diffeomorphic to the Lie group
    \(\operatorname{Spin}(7)\times S^1\), although every point of
    \(V_4(\Oct^2)\) is a critical point of the Gram map \(\mathcal F_4\).
    However, the space \(V_4(\Oct^3)\) is not even a \(\Ztwo\)-homology manifold.
\end{remark}

\noindent\textbf{Declaration on AI use.} ChatGPT (OpenAI) was used to assist with language editing,
exposition and literature searches during the preparation of this
paper. Mathematically, AI assistance was used to discuss the methods of local Smith theory. The authors take full responsibility for the final
text and its mathematical content.


\begin{thebibliography}{99}

\bibitem{BasuPollackRoy2006}
S.~Basu, R.~Pollack, and M.-F.~Roy,
\emph{Algorithms in Real Algebraic Geometry}, 2nd ed.,
Algorithms and Computation in Mathematics, vol.~10,
Springer-Verlag, Berlin, 2006.

\bibitem{Bredon1997}
G.~E.~Bredon,
\emph{Sheaf Theory}, 2nd ed.,
Graduate Texts in Mathematics, vol.~170,
Springer-Verlag, New York, 1997.

\bibitem{CadekMimuraVanzura2003}
M.~\v{C}adek, M.~Mimura, and J.~Van\v{z}ura,
\emph{The cohomology rings of real Stiefel manifolds with integer coefficients},
J. Math. Kyoto Univ. \textbf{43} (2003), 411--428.

\bibitem{Dold1963}
A.~Dold, \emph{Partitions of unity in the theory of fibrations},
Ann. of Math. (2) \textbf{78} (1963), 223--255.

\bibitem{Dundas2018}
B.~I.~Dundas, \emph{A Short Course in Differential Topology},
Cambridge Mathematical Textbooks,
Cambridge University Press, Cambridge, 2018.

\bibitem{Ehresmann1947}
C.~Ehresmann, \emph{Sur les espaces fibr\'es diff\'erentiables},
C. R. Acad. Sci. Paris \textbf{224} (1947), 1611--1612.

\bibitem{Hatcher2002}
A.~Hatcher, \emph{Algebraic Topology},
Cambridge University Press, Cambridge, 2002.

\bibitem{Hurewicz1955}
W.~Hurewicz, \emph{On the concept of fiber space},
Proc. Nat. Acad. Sci. U.S.A. \textbf{41} (1955), 956--961.

\bibitem{James1958}
I.~M.~James, \emph{Cross-sections of Stiefel manifolds},
Proc. London Math. Soc. (3) \textbf{8} (1958), 536--547.

\bibitem{James1959}
I.~M.~James, \emph{Spaces associated with Stiefel manifolds},
Proc. London Math. Soc. (3) \textbf{9} (1959), 115--140.

\bibitem{James1977}
I.~M.~James, \emph{The Topology of Stiefel Manifolds},
London Mathematical Society Lecture Note Series, vol.~24,
Cambridge University Press, Cambridge, 1976.


\bibitem{Kramer2002}
L.~Kramer,
\emph{Homogeneous spaces, Tits buildings, and isoparametric hypersurfaces},
Mem. Amer. Math. Soc. \textbf{158} (2002), no.~752.


\bibitem{QianTangYanClifford2022}
C.~Qian, Z.~Z.~Tang, and W.~J.~Yan,
\emph{Clifford systems, harmonic maps and metrics with nonnegative curvature},
Pacific J. Math. \textbf{320} (2022), 391--424.

\bibitem{QianTangYan2022}
C.~Qian, Z.~Z.~Tang, and W.~J.~Yan,
\emph{On two questions of James},
to appear in Adv. Math..

\bibitem{Raymond1965}
F.~Raymond, \emph{Local triviality for Hurewicz fiberings of manifolds},
Topology \textbf{3} (1965), 43--57.

\bibitem{Sun2026}
H.~Y.~Sun, \emph{New results on James' questions},
Acta Math. Sin. (Engl. Ser.) \textbf{42} (2026), 1099--1111.

\bibitem{Sutherland1964}
W.~A.~Sutherland,
\emph{A note on the parallelizability of sphere-bundles over spheres},
J. London Math. Soc. \textbf{39} (1964), 55--62.

\bibitem{Ungar1969}
G.~S.~Ungar, \emph{Conditions for a mapping to have the slicing structure property},
Pacific J. Math. \textbf{30} (1969), 549--553.

\bibitem{Yan2026}
X.~F.~Yan, \emph{Lifting obstructions and fibre geometry of octonionic Stiefel projections},
preprint, 2026.


\end{thebibliography}
\end{document}